\documentclass[11pt,a4paper]{article}
\usepackage[a4paper,margin=2.2cm]{geometry}
\usepackage[T1]{fontenc}
\usepackage{lmodern} 
\usepackage{amsmath,amssymb,amsthm}
\usepackage{enumitem}
\usepackage[colorlinks=true,linkcolor=blue,citecolor=blue,urlcolor=blue]{hyperref}

\newtheorem{theorem}{Theorem}[section]
\newtheorem{lemma}[theorem]{Lemma}
\newtheorem{proposition}[theorem]{Proposition}
\newtheorem{corollary}[theorem]{Corollary}
\theoremstyle{definition}
\newtheorem{definition}[theorem]{Definition}
\newtheorem{example}[theorem]{Example}
\newtheorem{question}{Question}
\theoremstyle{remark}
\newtheorem{remark}[theorem]{Remark}

\newcommand{\Q}{\mathcal{Q}}
\newcommand{\K}{\mathcal{K}}
\newcommand{\N}{\mathbb{N}}
\newcommand{\up}{{\uparrow}}
\newcommand{\dn}{{\downarrow}}
\newcommand{\cl}[1]{\overline{#1}}
\newcommand{\KIrr}{\mathsf{KIrr}}
\newcommand{\PS}{P_S}
\newcommand{\Sig}{\Sigma}
\title{\textbf{The minimal elements of a k-irreducible set\\ and products of co-sober spaces}}
\author{Kia Keng Giam$^{\mathrm{a},*}$ \qquad Weng Kin Ho$^{\mathrm{b}}$\\[8pt]
  \small $^{\mathrm{a}}$\,Temasek Junior College, Singapore\\[2pt]
  \small $^{\mathrm{b}}$\,National Institute of Education, Nanyang Technological University,
  Singapore\\[6pt]
  \small $^{*}$\,Corresponding author: \texttt{giamkiakeng@gmail.com}}
\date{}

\begin{document}
\maketitle

\begin{abstract}
A $T_0$ space is co-sober if every k-irreducible set (a nonempty compact saturated set that is not
the union of two proper compact saturated subsets) is the saturation of a point. As Xu and Ji
showed, a product of two co-sober spaces need not be co-sober. When is $X$ \emph{productively
co-sober}, that is, $X\times Y$ co-sober for every co-sober $Y$? We show that the minimal elements of
a k-irreducible set form an irreducible subspace. Using this, we prove that $X$ is productively
co-sober if it is (1)~sober and $T_1$, (2)~scattered, (3)~co-sober with all compact subsets
closed (due to Xu and Ji), or (4)~locally compact, coherent and weakly Hausdorff, for instance
stably locally compact. In particular, sober $T_1$ spaces are co-sober. Co-sobriety of $X$ and of
$X\times Y$ can be tested on irreducible closed subspaces of $X$. As an application, Scott spaces of continuous L-domains are
productively co-sober, although they need not be coherent. Finally we relate (4) to
Goubault-Larrecq's results on weakly Hausdorff spaces: (4) holds exactly when $X$ is locally compact
and coherent and all its irreducible closed sets are directed. Local compactness cannot be dropped
from the criterion (4): a compact, sober, coherent, weakly Hausdorff space need not be co-sober.


\end{abstract}

\section{Introduction}

A space is sober if every irreducible closed set is the closure of a unique point. Escard\'o, Lawson
and Simpson \cite[Definition~8.9]{ELS04} considered the analogue in which compact saturated sets
take the place of closed sets. A nonempty compact saturated set is \emph{k-irreducible} if it is not
the union of two proper compact saturated subsets. A $T_0$ space is \emph{co-sober} if every
k-irreducible set is the saturation $\up x=\{y:x\le y\}$ of a point $x$ in the specialization order.
Every set $\up x$ is k-irreducible; co-sobriety says that there are no others. For instance, every
Hausdorff space is co-sober. Escard\'o, Lawson and Simpson asked whether every sober space is
co-sober \cite[Problem~9.7]{ELS04}. Wen and Xu \cite{WX18} showed that this is not so, and Shen, Wu,
Xi and Zhao \cite{SWXZ20} gave a counterexample that is a Scott space.

Xu and Zhao \cite[\S9]{XZ21} then asked how co-sobriety behaves under the standard constructions of
non-Hausdorff topology. The answers are negative: Smyth power spaces \cite{XXJQ26s}, retracts
\cite{XXJQ26k} and products \cite[Theorem~5.3]{XJ26prod} of co-sober spaces need not be co-sober.
On the positive side, Giam \cite[Theorem~3.1]{Giam26} proved that retracts of well-filtered co-sober spaces are
co-sober. Here a space is \emph{well-filtered} if every open set that includes the intersection of a
filtered family of compact saturated sets includes a member of the family. This paper treats
products: \emph{which spaces $X$ are productively co-sober, that is, have a co-sober product $X\times Y$
with every co-sober space $Y$?} Xu and Ji \cite[Proposition~7.1]{XJ26prod} proved that every co-sober
\emph{KC space}, in which all compact subsets are closed, is productively co-sober.

\medskip\noindent\textbf{The tool.} For a compact saturated set $K$ let $\min K$ be the set of its
minimal elements in the specialization order; then $K$ is the saturation of $\min K$ (Lemma~\ref{lem:basic}(iii)). Our starting
point is Lemma~\ref{lem:minimal}: \emph{if $K$ is k-irreducible, then $\min K$ is an irreducible
subspace}, that is, any two nonempty relatively open subsets of $\min K$ meet. Lemma~\ref{lem:large}
adds: \emph{if, moreover, an open set $V$ meets $\min K$, then $K$ is the only compact saturated
subset of $K$ that includes $V\cap\min K$.}

\medskip\noindent\textbf{The main result.} A point $e$ of a subspace $E$ is \emph{isolated} in $E$
if $\{e\}$ is open in $E$. A space is \emph{locally compact} if every point has a neighbourhood base
of compact sets, and \emph{coherent} if the intersection of two compact saturated sets is compact.
It is \emph{weakly Hausdorff}, a notion of Keimel and Lawson \cite{KL05}, if for all compact
saturated sets $Q_1,Q_2$ and every open set $W\supseteq Q_1\cap Q_2$ there are open sets
$U\supseteq Q_1$ and $V\supseteq Q_2$ with $U\cap V\subseteq W$.

\begin{quote}
\textbf{Theorem~\ref{thm:positive}.} \textit{Let $X$ be a $T_0$ space that satisfies at least one of
the following conditions: \textup{(a)} every irreducible subspace $E$ of $X$ such that $\up E$ is
compact has an isolated point; \textup{(b)}~$X$ is locally compact, coherent and weakly Hausdorff.
Then $X\times Y$ is co-sober for every co-sober space $Y$.}
\end{quote}

Condition (a) holds for sober $T_1$ spaces, for co-sober KC spaces, and for \emph{scattered} spaces,
in which every nonempty subspace has an isolated point (Corollary~\ref{cor:classes}). So the theorem
contains the result of Xu and Ji. For a one-point space $Y$ it shows that every sober $T_1$ space is
co-sober; this answers the question of Escard\'o, Lawson and Simpson positively for $T_1$ spaces.
Every space with total specialization order satisfies (b) (Lemma~\ref{lem:wH}(ii)), and so does
every locally compact, coherent, well-filtered space (Lemma~\ref{lem:wH}(i)). The latter are exactly
the locally compact, coherent, sober spaces (see after Lemma~\ref{lem:wH}), which are called
\emph{stably locally compact}; the compact ones are called \emph{stably compact}.
That these spaces are themselves co-sober was known: spaces with total specialization order by
\cite[Corollary~5.2]{Giam26}, and locally compact coherent spaces by a theorem of Zhao, He and Wang
\cite{ZHW23}. Neither condition implies the other (see after Corollary~\ref{cor:classes}).

In the proof, let $K\subseteq X\times Y$ be k-irreducible. The projection $E$ of $\min K$ to $X$ is
irreducible by Lemma~\ref{lem:minimal}, and $\up E$, the projection of $K$, is compact; so in case (a) $E$ has an isolated point, which is
its greatest element because $E$ is irreducible. Condition (a) or (b) and Lemma~\ref{lem:large} show
that $E$ is a singleton $\{e\}$; then $K=\up e\times L$ with $L$ k-irreducible in $Y$
(Lemma~\ref{lem:fibre}). Case (b) uses Lemma~\ref{lem:box}:
if $X$ is coherent and weakly Hausdorff, then $K\cap(Q\times Y)$ is compact for all compact
saturated $K\subseteq X\times Y$ and $Q\subseteq X$. So, if $Q$ is a compact saturated
neighbourhood of a point $e\in E$, then $K\cap(Q\times Y)=K$ by Lemma~\ref{lem:large}, and
$E\subseteq Q$; by local compactness, $e$ is the least element of $E$, for every $e\in E$. Weak
Hausdorffness is needed in Lemma~\ref{lem:box} (Remark~\ref{rem:wf}). Proposition~\ref{prop:retractive}
replaces (b) by a condition on retractions: for any two distinct points of $X$ there are a saturated
set $Q$ that contains one of them in its interior and not the other, and a continuous retraction
$\rho$ of $X$ onto $Q$ with $x\le\rho(x)$ for all $x$. Then $\rho\times\mathrm{id}_Y$ maps $K$ onto
$K\cap(Q\times Y)$, which is therefore compact without Lemma~\ref{lem:box}. This condition holds for a
space that satisfies neither (a) nor (b) (Example~\ref{ex:retractive}).

\medskip\noindent\textbf{Localization, and an application to domains.} Lemma~\ref{lem:minimal} also
shows that a space is co-sober if each of its irreducible closed subspaces is; the converse holds
because closed subspaces of co-sober spaces are co-sober (Lemma~\ref{lem:subspaces}). Likewise,
$X\times Y$ is co-sober if and only if $F\times Y$ is co-sober for every irreducible closed subspace
$F$ of $X$ (Corollary~\ref{cor:localize}). So the hypotheses of Theorem~\ref{thm:positive}, or the condition
of Proposition~\ref{prop:retractive}, need only hold on the irreducible closed subspaces
(Corollary~\ref{cor:localpositive}).

\begin{quote}
\textbf{Corollary~\ref{cor:Ldomain}.} \textit{Let $M$ be a continuous L-domain, that is, a
continuous dcpo in which every set $\dn z$ is a complete lattice, and let $\Sig M$ be $M$ with the
Scott topology. Then $\Sig M\times Y$ is co-sober for every co-sober space $Y$.}
\end{quote}

By Corollary~\ref{cor:localize} it suffices to treat the irreducible closed subspaces of $\Sig M$,
which are the sets $\dn z$, $z\in M$, because $\Sig M$ is sober. They are Scott spaces of
continuous lattices, which satisfy (b) (Lemma~\ref{lem:contlattice}). We localize first because
$\Sig M$ itself need not be coherent, and need not satisfy (a) or (b) (Example~\ref{ex:Ldomain}).

\medskip\noindent\textbf{Further results.} In a sober space, a k-irreducible set that is not the
saturation of a point has infinitely many minimal elements, and their supremum belongs to the set
(Corollary~\ref{cor:sup}). A KC space is co-sober if and only if all its compact subspaces are sober
(Proposition~\ref{prop:KC}).

\medskip\noindent\textbf{Weakly Hausdorff spaces.} Section~\ref{sec:wH} relates condition (b) and
Lemmas~\ref{lem:minimal} and~\ref{lem:box} to the results of Goubault-Larrecq \cite{GL23} on weakly
Hausdorff spaces; the notions used in this paragraph and the next are recalled there. A monotone
convergence space satisfies (b) if and only if it is stably locally compact, equivalently, locally
compact and locally strongly sober; this is known \cite{GHKLMS03,GL23}
(Proposition~\ref{prop:slc}). In general, a space satisfies (b) if and only if it is locally
compact and coherent and each of its irreducible closed subsets is directed in the specialization
order (Proposition~\ref{prop:charb}). Here ``only if'' is due to Goubault-Larrecq
(Lemma~\ref{lem:directed}), and ``if'' rests on the fact that the sobrification of a locally
compact, coherent space is stably locally compact, which follows from known results
\cite{AJ94,GL17} (Lemma~\ref{lem:sobrification}, with a direct proof). Local compactness cannot be
omitted from (b) in Theorem~\ref{thm:positive}: the upper topology of a complete lattice is sober
and coherent \cite{XSXZ20,XYC26}, and it is compact and weakly Hausdorff
(Proposition~\ref{prop:upper}), but it need not be co-sober, by an example of Wen and Xu
\cite{WX18} (Example~\ref{ex:isbell}).

A \emph{lens} is a nonempty intersection of a compact saturated set with a closed set. In a weakly
Hausdorff space the down-closure of every lens is closed \cite[Theorem~6.4]{GL23}.
Lemma~\ref{lem:box} uses weak Hausdorffness only through this property, and for locally compact
spaces the property is equivalent to weak Hausdorffness (Proposition~\ref{prop:lens},
Corollary~\ref{cor:box}). Every nonempty compact saturated set $K$ has a least lens with saturation
$K$, and this lens is irreducible if $K$ is k-irreducible (Proposition~\ref{prop:leastlens}).
Finally, by the Hofmann--Mislove theorem, a sober space is co-sober if and only if every proper
Scott-open filter of its lattice of open sets that is meet-irreducible among the Scott-open
filters is completely prime (Proposition~\ref{prop:frames}).

\medskip\noindent\textbf{Organization.} Section~\ref{sec:prelim} recalls the preliminaries.
Sections~\ref{sec:minimal}--\ref{sec:complements} prove the general results, and
Section~\ref{ssec:Ldomain} treats continuous L-domains. Section~\ref{sec:wH} contains the results
on weakly Hausdorff spaces; no statement or proof of
Sections~\ref{sec:prelim}--\ref{ssec:Ldomain} depends on it. Section~\ref{sec:questions} asks
whether the product of two locally compact, sober, co-sober spaces is co-sober.

\section{Preliminaries}\label{sec:prelim}

All spaces are $T_0$, and $\N=\{0,1,2,\dots\}$. We recall the notation of \cite{Giam26}. The
\emph{specialization order} of a space $X$ is $x\le y\iff x\in\cl{\{y\}}$; thus $\cl{\{y\}}=\dn y$,
open sets are upper sets, closed sets are lower sets, and a set is \emph{saturated} (an intersection
of open sets) exactly when it is an upper set. \emph{Compact} means that every open cover has a
finite subcover; no separation is assumed. Equivalently, a set is compact if every cover of it by a
family of open sets that is closed under finite unions has a member that includes it; we use this
form freely. We write $\Q(X)$ for the set of nonempty compact saturated subsets of $X$, and $\up_X$,
$\dn_X$ for up- and down-closure in $X$, dropping the index when it is clear. Subspaces carry
the subspace topology, and their specialization order is the restriction of the ambient one. For
$K\in\Q(X)$, $\min K$ is the set of its minimal elements.

\begin{definition}[{\cite[Definition~8.9]{ELS04}}]\label{def:kirr}
A set $K\in\Q(X)$ is \emph{k-irreducible} if $K=K_1\cup K_2$ with $K_1,K_2\in\Q(X)$ implies $K=K_1$ or
$K=K_2$. We write $\KIrr(X)$ for the set of k-irreducible members of $\Q(X)$. A set of the form
$\up_Xa$ is called \emph{principal}. The space $X$ is \emph{co-sober} if every member of $\KIrr(X)$
is principal.
\end{definition}

A nonempty subset $A$ of $X$ is \emph{irreducible} if $A\subseteq F_1\cup F_2$ with $F_1,F_2$ closed
implies $A\subseteq F_1$ or $A\subseteq F_2$. Equivalently, the subspace $A$ is not the union of two
proper relatively closed subsets; equivalently, any two nonempty relatively open subsets of $A$
intersect. The closure of an irreducible set is irreducible, and so is its image under a continuous
map. The introduction defines isolated points and sober, well-filtered, coherent, locally compact,
stably locally compact, stably compact, scattered, KC and weakly Hausdorff spaces. A family of sets
is \emph{filtered} if it
is nonempty and any two of its members include a third member. Sober spaces are well-filtered
\cite[Chapter~8]{GL13}. Hausdorff spaces are KC, and KC spaces are $T_1$. Weak
Hausdorffness is due to Keimel and Lawson \cite{KL05}, who require
its condition only for $Q_1=\up x$ and $Q_2=\up y$; this is also the definition in
\cite[Definition~2.1]{GL23}. The form with compact saturated sets is
\cite[Definition~3.1]{XJ26coh}. The two forms are equivalent \cite[Lemma~6.6]{KL05} (see also
\cite[Fact~5.2]{GL23}). The proof is a routine compactness argument: apply the condition of Keimel
and Lawson to all pairs $(x,y)$ with $x\in Q_1$ and $y\in Q_2$, as in the proof of
Lemma~\ref{lem:basic}(iv) below. For
$W=\emptyset$ the condition says that disjoint compact saturated sets have disjoint open
neighbourhoods.

The next lemma collects standard facts; for (i) and (ii) see also \cite[Lemma~2.2]{Giam26}.

\begin{lemma}\label{lem:basic}
Let $X$ and $Y$ be spaces.
\begin{enumerate}[label=(\roman*),align=right]
  \item Every continuous map is monotone for the specialization orders.
  \item If $C\subseteq X$ is compact, then $\up_XC$ is compact and saturated.
  \item If $K\in\Q(X)$, then every element of $K$ is above an element of $\min K$. Hence
        $K=\up\min K$, and $K$ is principal if and only if it has a least element.
  \item If $A\subseteq X$ and $B\subseteq Y$ are compact and $A\times B\subseteq G$ with $G$ open in
        $X\times Y$, then there are open sets $U\supseteq A$ and $V\supseteq B$ with $U\times
        V\subseteq G$.
  \item The specialization order of $X\times Y$ is coordinatewise, and $K\times L\in\Q(X\times Y)$
        for $K\in\Q(X)$, $L\in\Q(Y)$.
\end{enumerate}
\end{lemma}

\begin{proof}
(i) If $f$ is continuous, $x\le y$ and $V$ is an open neighbourhood of $f(x)$, then $f^{-1}(V)$
contains $x$, hence $y$. (ii) An open cover of $\up C$ covers $C$; finitely many of its members cover
$C$, and their union is an upper set. (iii) Let $k\in K$ and let $C$ be a nonempty chain in
$K\cap\dn k$. The sets $K\cap\dn c$, $c\in C$, are nonempty closed subsets of the compact space $K$,
and they form a chain; so they have a common point, which is a lower bound of $C$ in $K\cap\dn k$. By
Zorn's lemma $K\cap\dn k$ has a minimal element, and it is minimal in $K$. (iv) If $A$ or $B$ is
empty, take $U=\emptyset$, $V=Y$ or $U=X$, $V=\emptyset$. Otherwise fix $x\in A$. For each $y\in B$
choose open sets $U_y\ni x$ and $V_y\ni y$ with $U_y\times V_y\subseteq G$. As $B$ is compact,
$B\subseteq V_{y_1}\cup\dots\cup V_{y_r}$ for some $y_1,\dots,y_r$; put $U^x=U_{y_1}\cap\dots\cap
U_{y_r}$ and $V^x=V_{y_1}\cup\dots\cup V_{y_r}$, so that $x\in U^x$, $B\subseteq V^x$ and $U^x\times
V^x\subseteq G$. As $A$ is compact, $A\subseteq U^{x_1}\cup\dots\cup U^{x_s}$ for some
$x_1,\dots,x_s$, and $U=U^{x_1}\cup\dots\cup U^{x_s}$, $V=V^{x_1}\cap\dots\cap V^{x_s}$ are as
required. (v) The first statement is clear, and it shows that $K\times L$ is an upper set. Let
$\mathcal G$ be a family of open sets, closed under finite unions, that covers $K\times L$. For each
$x\in K$ the set $\{x\}\times L$ is compact, so some member of $\mathcal G$ includes it, and by (iv)
this member includes a set $U_x\times L$ with $U_x$ an open neighbourhood of $x$. Finitely many of
the sets $U_x$ cover $K$, so a member of $\mathcal G$ includes $K\times L$.
\end{proof}

\begin{lemma}[Wen and Xu {\cite[Theorem~2.9]{WX18}}]\label{lem:subspaces}
Closed subspaces of a co-sober space are co-sober.
\end{lemma}

\begin{proof}
Let $X$ be co-sober, $A\subseteq X$ closed and $K\in\KIrr(A)$. Then $\up_XK\in\Q(X)$ and $A\cap\up_XK=K$. If $\up_XK=K_1\cup K_2$ with
$K_1,K_2\in\Q(X)$, then $K=(K_1\cap A)\cup(K_2\cap A)$, where each $K_i\cap A$ is closed in $K_i$,
hence compact, and saturated in $A$. Discarding an empty set among the two if necessary, we get
$K=K_i\cap A$ for some $i$, as $K$ is k-irreducible in $A$. So $K\subseteq K_i$ and $\up_XK=K_i$. Hence
$\up_XK\in\KIrr(X)$, and $\up_XK=\up_Xa$ for some $a$, as $X$ is co-sober. As $a\in\up_XK$, there is $k\in K$ with $k\le a$, and $a\le k$ because
$k\in\up_Xa$; so $a=k\in A$ and $K=A\cap\up_Xa=\up_Aa$.
\end{proof}

The \emph{Smyth power space} $\PS(X)$ of $X$ is the set $\Q(X)$ with the upper Vietoris topology,
which has the sets $\Box U=\{Q\in\Q(X):Q\subseteq U\}$, $U$ open in $X$, as a base. The next lemma is half of a standard lemma \cite[Lemma~2.6]{JX26loc}.

\begin{lemma}\label{lem:union}
Let $Z$ be a space and $\mathcal C$ a compact subset of $\PS(Z)$. Then $\bigcup\mathcal C$ is a compact
subset of $Z$.
\end{lemma}

\begin{proof}
We may assume $\mathcal C\neq\emptyset$. Let $\mathcal O$ be a family of open sets, closed under
finite unions, that covers $\bigcup\mathcal C$. Every $Q\in\mathcal C$ is compact, so $Q\subseteq O$
for some $O\in\mathcal O$. Hence $\{\Box O:O\in\mathcal O\}$ covers $\mathcal C$, finitely many sets
$\Box O_1,\dots,\Box O_n$ with $n\ge1$ cover $\mathcal C$, and $\bigcup\mathcal C\subseteq
O_1\cup\dots\cup O_n\in\mathcal O$.
\end{proof}

\section{The minimal elements of a k-irreducible set}\label{sec:minimal}

This section proves the two lemmas on which the paper rests, Lemmas~\ref{lem:minimal}
and~\ref{lem:large}.

\begin{lemma}\label{lem:minimal}
Let $X$ be a $T_0$ space and $K\in\KIrr(X)$. Then $\min K$ is an irreducible subspace of $X$.
\end{lemma}

\begin{proof}
$\min K$ is nonempty by Lemma~\ref{lem:basic}(iii). Suppose $\min K\subseteq F_1\cup F_2$ with
$F_1,F_2$ closed in $X$ and $\min K\not\subseteq F_i$ for $i=1,2$. The sets $C_i=K\cap F_i$ are
closed in $K$, hence compact, and nonempty; so $K_i=\up C_i$ belongs to $\Q(X)$, and $K_i\subseteq K$
because $K$ is an upper set. As $\min K\subseteq C_1\cup C_2$ and $K=\up\min K$, we get
$K=K_1\cup K_2$. Let $m\in\min K\setminus F_i$. If $m\in K_i$, then $c\le m$ for some $c\in
C_i\subseteq K$; by minimality $c=m$, so $m\in F_i$, which is false. So $K_1$ and $K_2$ are proper
subsets of $K$, and $K$ is not k-irreducible.
\end{proof}

\begin{corollary}\label{cor:sup}
Let $X$ be sober and $K\in\KIrr(X)$. Then $\min K$ has a supremum $z$ in the specialization order;
$z$ belongs to $K$ and to the closure of $\min K$; and $K$ is principal if and only if $z\in\min K$.
If $K$ is not principal, then $\min K$ is an infinite antichain and is not closed in $K$.
\end{corollary}

\begin{proof}
By Lemma~\ref{lem:minimal} the closure of $\min K$ is an irreducible closed set, so it is $\dn z$ for
a unique $z$. Then $z$ is an upper bound of $\min K$; if $u$ is another one, then
$\min K\subseteq\dn u$, so $\dn z\subseteq\dn u$ and $z\le u$. Hence $z=\sup\min K$, and $z\in K$
because $z$ is above a point of $\min K$ and $K$ is an upper set. If $K=\up a$, then $\min K=\{a\}$
and $z=a$. Conversely, if $z\in\min K$, then every element of $\min K$ is below the minimal element
$z$, so $\min K=\{z\}$ and $K=\up z$. Finally, a finite antichain $F$ is a discrete subspace: for
distinct $m,m'\in F$ there is an open set that contains $m$ and not $m'$, and the intersection of
these sets over $m'\in F\setminus\{m\}$ meets $F$ in $\{m\}$. A discrete irreducible space is a
singleton; so if $K$ is not principal, $\min K$ is infinite, and $z\in K\cap\cl{\min K}\setminus\min
K$.
\end{proof}

\begin{lemma}\label{lem:large}
Let $X$ be a $T_0$ space, $K\in\KIrr(X)$, and $V$ an open set that meets $\min K$. If $Q\subseteq K$
is a compact saturated set with $V\cap\min K\subseteq Q$, then $Q=K$.
\end{lemma}

\begin{proof}
The set $K\setminus V$ is closed in $K$, so $K'=\up(K\setminus V)$ is compact, saturated and included
in $K$; it may be empty. Let $k\in K$ and choose $a\in\min K$ with $a\le k$. If $a\in V$, then $a\in
Q$ and $k\in Q$; otherwise $a\in K\setminus V$ and $k\in K'$. So $K=Q\cup K'$. A point $a\in
V\cap\min K$ does not belong to $K'$: otherwise $a\ge k$ for some $k\in K\setminus V$, and $k=a$ by
minimality. So $K'\ne K$, and therefore $Q=K$: directly if $K'=\emptyset$, and because $K$ is
k-irreducible otherwise.
\end{proof}

\section{Products with a co-sober space}\label{sec:products}

This section proves the main theorem, Theorem~\ref{thm:positive}. We write $\pi_X$ and $\pi_Y$
for the projections of $X\times Y$.

\begin{lemma}\label{lem:fibre}
Let $X$ and $Y$ be $T_0$ spaces and $K\in\KIrr(X\times Y)$, and suppose that $\pi_X(\min K)$ is a
singleton $\{e\}$. Then $L=\pi_Y(K)$ belongs to $\KIrr(Y)$, and $K=\up_Xe\times L$. Hence $K$ is
principal if $Y$ is co-sober.
\end{lemma}

\begin{proof}
$L$ is compact, and it is an upper set because $K$ is. Every $k\in K$ is above some $(e,y')\in\min K$,
so $k\in\up_Xe\times L$. Conversely let $x\ge e$ and $y\in L$. Then $(x'',y)\in K$ for some $x''$, and
$(x'',y)\ge(e,y'')$ for some $(e,y'')\in\min K$; so $(e,y)\ge(e,y'')$ belongs to $K$, and so does
$(x,y)$. Thus $K=\up_Xe\times L$. If $L=L_1\cup L_2$ with $L_1,L_2\in\Q(Y)$, then
$K=(\up_Xe\times L_1)\cup(\up_Xe\times L_2)$ is a union of two members of $\Q(X\times Y)$, by
Lemma~\ref{lem:basic}(v); so $K=\up_Xe\times L_i$ and $L=L_i$ for some $i$. Hence $L\in\KIrr(Y)$. If
$Y$ is co-sober, then $L=\up_Yy$ for some $y$, and $K=\up_{X\times Y}(e,y)$.
\end{proof}

\begin{lemma}\label{lem:wH}
\begin{enumerate}[label=(\roman*),align=right]
  \item Every locally compact, coherent, well-filtered space is weakly Hausdorff.
  \item Every $T_0$ space whose specialization order is total is locally compact, coherent and
        weakly Hausdorff.
\end{enumerate}
\end{lemma}

\begin{proof}
(i) Let $Q_1,Q_2\in\Q(X)$ and let $W$ be an open set with $Q_1\cap Q_2\subseteq W$. For $i=1,2$ let
$\mathcal N_i$ be the family of all members of $\Q(X)$ whose interior includes $Q_i$. It suffices to
find $N_1\in\mathcal N_1$ and $N_2\in\mathcal N_2$ with $N_1\cap N_2\subseteq W$: then the interiors
$U$ of $N_1$ and $V$ of $N_2$ are as required. Every open set $O\supseteq Q_i$ includes a member of
$\mathcal N_i$: each point of $Q_i$ has a compact saturated
neighbourhood inside $O$, finitely many of the interiors cover $Q_i$, and the union of these finitely
many neighbourhoods belongs to $\mathcal N_i$. Hence $\mathcal N_i$ is nonempty, and it is
filtered: for $N,N'\in\mathcal N_i$ apply this to the intersection $O$ of their interiors. Moreover
$\bigcap\mathcal N_i=Q_i$, because $Q_i$ is saturated. The sets $N_1\cap N_2$ with $N_i\in\mathcal N_i$
are saturated, they are compact because $X$ is coherent, and they form a filtered family with
intersection $Q_1\cap Q_2\subseteq W$. If one of them is empty, we are done. Otherwise the family lies in $\Q(X)$, and well-filteredness gives the
required $N_1\cap N_2\subseteq W$.

(ii) Let $q\in U$ with $U$ open. If $U$ contains no point $s<q$, then $U=\up q$ is a compact open
neighbourhood of $q$. Otherwise choose $s\in U$ with $s<q$ and an open set $V$ with $q\in V$ and
$s\notin V$. Every $v\in V$ satisfies $v\not\le s$, that is, $v>s$; so $V\subseteq\up s\subseteq U$,
and $\up s$ is a compact neighbourhood of $q$ inside $U$. So $X$ is locally compact. Compact
saturated sets are upper sets of a chain; so of two of them one includes the other, say
$Q_1\subseteq Q_2$. Then $Q_1\cap Q_2=Q_1$ is compact, and if $Q_1\subseteq W$ with $W$ open, then
$U=W$ and $V=X$ are as required.
\end{proof}

Keimel and Lawson \cite[Lemma~8.1]{KL05} proved (i) for sober spaces (see also
\cite[Proposition~2.2(2)]{GL23}); this is no restriction, because a locally
compact well-filtered space is sober \cite[Chapter~8]{GL13}. So (i) says that stably locally compact
spaces are weakly Hausdorff.

\begin{lemma}\label{lem:box}
Let $X$ be a coherent, weakly Hausdorff space, $Y$ a $T_0$ space, $K\in\Q(X\times Y)$ and
$Q\in\Q(X)$. Then $K\cap(Q\times Y)$ is compact.
\end{lemma}

\begin{proof}
We show that $K\cap(Q\times Y)$ is the union of a compact family of compact saturated sets, that
is, of a compact subset of $\PS(X\times Y)$; then Lemma~\ref{lem:union} applies.

\emph{Step 1: the map $x\mapsto\up x\cap Q$ is upper semicontinuous.} That is,
\begin{equation}\label{eq:usc}
  \parbox{0.86\textwidth}{for every $x\in X$ and every open set $U\supseteq\up x\cap Q$ there is an
  open set $O\ni x$ such that $\up x'\cap Q\subseteq U$ for all $x'\in O$.}
\end{equation}
Indeed, as $X$ is weakly Hausdorff, there are open sets $O\supseteq\up x$ and $O'\supseteq Q$ with
$O\cap O'\subseteq U$, and $\up x'\cap Q\subseteq O\cap O'$ for $x'\in O$.

\emph{Step 2: a compact family.} Put $\psi(x,y)=(\up x\cap Q)\times\up y$. As members of
$\PS(X\times Y)$ are nonempty, we restrict $\psi$ to the set $K^*=\{(x,y)\in K:\up x\cap
Q\neq\emptyset\}$, on which it is nonempty. By \eqref{eq:usc} with $U=\emptyset$, the set
$O_\emptyset=\{x:\up x\cap Q=\emptyset\}$ is open; so $K^*=K\setminus(O_\emptyset\times Y)$ is closed in
$K$, hence compact. For $(x,y)\in K^*$ the set $\psi(x,y)$ belongs to $\Q(X\times Y)$ by coherence
and Lemma~\ref{lem:basic}(v). The map $\psi\colon
K^*\to\PS(X\times Y)$ is continuous. Let $\psi(x,y)\subseteq G$ with $G$ open.
Lemma~\ref{lem:basic}(iv) gives open sets $U\supseteq\up x\cap Q$ and $V\ni y$ with $U\times
V\subseteq G$. Choose $O$ by \eqref{eq:usc} for this $x$ and this $U$. Then every $(x',y')\in
K^*\cap(O\times V)$ satisfies $\psi(x',y')\subseteq U\times V\subseteq G$. So $\psi(K^*)$ is compact, and so is $\bigcup\psi(K^*)$, by
Lemma~\ref{lem:union}.

\emph{Step 3: $\bigcup\psi(K^*)=K\cap(Q\times Y)$.} A point of $\psi(x,y)$ is above
$(x,y)\in K$ and has its first coordinate in $Q$; and a point $(x,y)\in K\cap(Q\times Y)$ belongs to
$K^*$ and to $\psi(x,y)$.
\end{proof}

Step~1 of this proof is known. Recall that a lens of $X$ is a nonempty intersection of a compact
saturated set with a closed set. Statement \eqref{eq:usc}, taken for all $Q\in\Q(X)$ together, says
exactly that the down-closure of every lens of $X$ is closed (Proposition~\ref{prop:lens}(i)). In
this form, Step~1 is a theorem of Goubault-Larrecq \cite[Theorem~6.4]{GL23}. Step~1 is also a
special case of a lemma of Xiao and Jia \cite[Lemma~3.4]{XJ26coh}.

\begin{theorem}\label{thm:positive}
Let $X$ be a $T_0$ space that satisfies at least one of the following conditions:
\begin{enumerate}[label=\textup{(\alph*)},align=right]
  \item every irreducible subspace $E$ of $X$ such that $\up_XE$ is compact has an isolated point;
  \item $X$ is locally compact, coherent and weakly Hausdorff.
\end{enumerate}
Then $X\times Y$ is co-sober for every co-sober space $Y$. In particular $X$ is co-sober.
\end{theorem}

\begin{proof}
Let $K\in\KIrr(X\times Y)$, $A=\min K$ and $E=\pi_X(A)$. By Lemma~\ref{lem:fibre} it suffices to show
that $E$ is a singleton. By Lemma~\ref{lem:minimal}, $A$ is irreducible, so $E$ is an irreducible
subspace of $X$; and $\up_XE=\pi_X(K)$ by Lemma~\ref{lem:basic}(iii), so $\up_XE$ is compact. In each case we apply
Lemma~\ref{lem:large} to an open set $V\times Y$ that meets $A$ and to a compact saturated subset
of $K$ that includes $(V\times Y)\cap A$.

\emph{Case \textup{(a)}.} By condition (a), applied to $E$, there are $e\in E$ and an open set
$O\subseteq X$ with $O\cap E=\{e\}$. \emph{Step 1: $e$ is the greatest element of $E$.} Let
$e'\in E$, and let $O'$ be an open set that contains $e'$. As $E$ is irreducible, its nonempty
relatively open subsets $O'\cap E$ and $\{e\}$ meet; so $e\in O'$. Hence $e'\le e$. \emph{Step 2:
with $L_e=\{y\in Y:(e,y)\in K\}$, the set $K^1=\up_Xe\times L_e$ is a compact saturated subset of
$K$.} The set $L_e$ is a nonempty upper set. The set $K\cap(\dn_Xe\times Y)$ is closed in $K$, hence
compact, and its image under $\pi_Y$ is $L_e$: if $(x,y)\in K$ and $x\le e$, then $(e,y)\in K$. So
$L_e\in\Q(Y)$, and $K^1\in\Q(X\times Y)$ by Lemma~\ref{lem:basic}(v). \emph{Step 3: $K^1=K$, so
$E=\{e\}$.} The open set $O\times Y$ meets $A$, and $(O\times Y)\cap A\subseteq\{e\}\times
L_e\subseteq K^1$. By Lemma~\ref{lem:large}, $K^1=K$. Hence $E\subseteq\pi_X(K)=\up_Xe$, and
$E=\{e\}$ by Step~1.

\emph{Case \textup{(b)}.} Let $e\in E$ and let $U$ be an open neighbourhood of $e$. By local
compactness, choose $Q\in\Q(X)$ with $Q\subseteq U$
whose interior $V$ contains $e$. The set $K\cap(Q\times Y)$ is compact by Lemma~\ref{lem:box}, it is
saturated and included in $K$, and it includes $(V\times Y)\cap A$; and $V\times Y$ meets $A$. By
Lemma~\ref{lem:large}, $K\cap(Q\times Y)=K$, so $E\subseteq Q\subseteq U$. Thus every point of $E$
lies in every open neighbourhood of $e$, that is, $e\le e'$ for all $e'\in E$. As $e\in E$ was
arbitrary, $E$ is a singleton.

The last statement of the theorem is the case of a one-point space $Y$.
\end{proof}

\begin{corollary}\label{cor:classes}
Let $Y$ be a co-sober space. Then $X\times Y$ is co-sober in each of the following cases.
\begin{enumerate}[label=(\roman*),align=right]
  \item $X$ is sober and $T_1$; for instance, $X$ is Hausdorff.
  \item $X$ is a scattered $T_0$ space; for instance, a poset with the ascending chain condition and
        its Alexandroff topology, in which all upper sets are open.
  \item $X$ is a co-sober KC space \textup{(Xu and Ji \cite[Proposition~7.1]{XJ26prod})}.
  \item $X$ is locally compact, coherent and well-filtered, that is, stably locally compact; for
        instance, $X$ is stably compact.
  \item The specialization order of $X$ is total.
\end{enumerate}
In particular, in each of these cases $X$ is co-sober.
\end{corollary}

\begin{proof}
In cases (i)--(iii) condition (a) of Theorem~\ref{thm:positive} holds. (i) The closure of an
irreducible subspace $E$ is the closure of a point, which is that point because $X$ is $T_1$; so $E$
is a singleton. (ii) is immediate from the definition of a scattered space; in a poset with the
ascending chain condition every nonempty subset $S$ has a maximal element $s$, and $S\cap\up
s=\{s\}$. (iii) Let $E$ be irreducible with $\up E$ compact. As $X$ is $T_1$, $E=\up E$ is a nonempty
compact saturated set. If $E=K_1\cup K_2$ with $K_1,K_2$ compact, then $K_1$ and $K_2$ are closed, so
$E=K_1$ or $E=K_2$ because $E$ is irreducible. So $E\in\KIrr(X)$, and $E$ is a singleton because $X$
is co-sober and $T_1$. In cases (iv) and (v) condition (b) holds, by Lemma~\ref{lem:wH}(i)
and~(ii); recall that sober spaces are well-filtered.
\end{proof}

By induction on the number of factors, Theorem~\ref{thm:positive} shows that a finite product of
spaces each of which satisfies (a) or (b) is co-sober.

Neither condition of Theorem~\ref{thm:positive} implies the other. The unit interval with the open
sets $\emptyset$, $[0,1]$ and $(t,1]$, $0\le t<1$, satisfies (b), by Lemma~\ref{lem:wH}(ii). It does
not satisfy (a): its subspace $[0,1)$ is irreducible, its saturation $[0,1]$ is compact, and it has
no isolated point. In the other direction, let $X$ be an uncountable set with the co-countable
topology, whose closed sets are $X$ and its countable subsets. All compact subsets of $X$ are
finite: if $A\subseteq X$ is infinite and $a_1,a_2,\dots$ are distinct points of $A$, the open sets
$X\setminus\{a_m:m\ge n\}$, $n\ge1$, increase, cover $A$, and none of them includes $A$. So $X$ is a
KC space, and it is co-sober: its k-irreducible sets are finite, hence singletons. It satisfies (a) (see the proof of
Corollary~\ref{cor:classes}(iii)), and it is not locally compact: its compact sets are finite, and its nonempty open sets are
uncountable.

\begin{remark}\label{rem:wf}
Weak Hausdorffness cannot be omitted from Lemma~\ref{lem:box}, even for locally compact coherent
spaces. Below we give such a space $X$ that is not weakly Hausdorff, a space $Y$, a set
$K\in\Q(X\times Y)$ and a set $Q\in\Q(X)$ such that $K\cap(Q\times Y)$ is not compact.
Let $X=\N\cup\{a\}$ with $a\notin\N$, and put $U_n=\{m\in\N:m\ge n\}$ for $n\in\N$. The open sets
of $X$ are $\emptyset$ and the sets $U_n$ and $U_n\cup\{a\}$, $n\in\N$. The specialization order of
$X$ is the usual order of $\N$, with $a$ incomparable to all other points; so $U_n=\up n$. The
nonempty saturated sets are $\up n$, $\{a\}$ and $\up
n\cup\{a\}$, and all of them are compact, because an open set that contains $n$ includes $\up n$. So
$X$ is coherent, and it is locally compact, because the sets $\up n$ and $\up n\cup\{a\}$ are open.
It is not weakly Hausdorff: the disjoint compact saturated sets $\{a\}$ and $\up0$ have no disjoint
neighbourhoods.

Let $Y=\N\cup\{\infty\}$ be the one-point compactification of the discrete space
$\N$, and let $K=\{(a,\infty)\}\cup\bigcup_{n\in\N}\up(n,n)$, where $\up(n,n)=\up n\times\{n\}$. This
is an upper set of $X\times Y$. It is compact. Indeed, let $\mathcal G$ be an open cover of $K$. Some
$G\in\mathcal G$ contains $(a,\infty)$, and hence includes a basic open set $U\times V$ that contains
$(a,\infty)$. There is $n_0$ such that $\up n_0\subseteq U$ and $V$ contains every $n\ge n_0$; so
$\up(n,n)\subseteq G$ for $n\ge n_0$. Each of the finitely many sets $\up(n,n)$ with $n<n_0$ is
included in every open set that contains $(n,n)$. So finitely many members of $\mathcal G$ cover
$K$. But for $Q=\up0$ the set $K\cap(Q\times Y)=\bigcup_n\up(n,n)$ is a union of infinitely many pairwise disjoint
nonempty open subsets of $X\times Y$, so it is not compact.
\end{remark}

\section{Complements to the main theorem}\label{sec:complements}

This section contains three complements to Theorem~\ref{thm:positive}: a characterization of the
co-sober KC spaces, a variant of condition (b) that uses retractions, and the reduction to irreducible
closed subspaces. The last is used in Section~\ref{ssec:Ldomain}.

\subsection{KC spaces}

\begin{proposition}\label{prop:KC}
For a KC space $X$ the following are equivalent:
\begin{enumerate}[label=(\roman*),align=right]
  \item $X$ is co-sober;
  \item every compact irreducible subspace of $X$ is a singleton;
  \item every compact subspace of $X$ is sober.
\end{enumerate}
In particular a compact KC space is co-sober if and only if it is sober.
\end{proposition}

\begin{proof}
$X$ is $T_1$, so $\Q(X)$ is the set of nonempty compact subsets and the principal sets are the
singletons. Let $K$ be a nonempty compact subset. A subset of $K$ is compact if and only if it is
closed in $K$: compact subsets of $X$ are closed in $X$, and closed subsets of $K$ are compact. So
$K\in\KIrr(X)$ if and only if $K$ is not the union of two proper relatively closed subsets, that is,
if and only if $K$ is an irreducible subspace. This proves (i)$\Leftrightarrow$(ii). If (ii) holds
and $K$ is a compact subspace, then every irreducible closed subset of $K$ is a compact irreducible
subspace of $X$, hence a singleton, and $K$ is sober. If (iii) holds and $K$ is a compact irreducible
subspace, then $K$ is an irreducible closed subset of the sober $T_1$ space $K$, hence a singleton.
For the last statement, a compact co-sober KC space is sober by (iii), and a sober KC space is
co-sober by Corollary~\ref{cor:classes}(i), because it is $T_1$.
\end{proof}

Xu and Ji observe the equivalence of k-irreducibility and irreducibility for compact KC spaces
\cite[proof of Lemma~5.1]{XJ26prod}.

\subsection{Neighbourhoods that are retracts}

\begin{proposition}\label{prop:retractive}
Let $X$ be a $T_0$ space with the following property: for any two distinct points of $X$ there are a
saturated set $Q\subseteq X$ and a continuous map $\rho\colon X\to X$ such that
\begin{enumerate}[label=\textup{(\arabic*)},align=right]
  \item $Q$ contains one of the two points in its interior and does not contain the other;
  \item $\rho(X)\subseteq Q$, $x\le\rho(x)$ for all $x\in X$, and $\rho(x)=x$ for all $x\in Q$.
\end{enumerate}
Then $X\times Y$ is co-sober for every co-sober space $Y$.
\end{proposition}

\begin{proof}
Let $K$, $A$ and $E$ be as in the proof of Theorem~\ref{thm:positive}; by Lemma~\ref{lem:fibre} it
suffices to show that $E$ is a singleton. Suppose that $E$ has two distinct points, and choose $Q$
and $\rho$ for them; let $e$ be the one that lies in the interior $V$ of $Q$, and $e'$ the other
one.

\emph{Step 1: $K\cap(Q\times Y)$ is compact.} The map $\rho\times\mathrm{id}_Y$ is continuous, so
$K'=(\rho\times\mathrm{id}_Y)(K)$ is compact. We claim that $K'=K\cap(Q\times Y)$. If $(x,y)\in K$,
then $(\rho(x),y)$ is above $(x,y)$ in the specialization order of $X\times Y$, so it belongs to the
upper set $K$, and $\rho(x)\in Q$. Conversely, if $(x,y)\in K$ and $x\in Q$, then
$(x,y)=(\rho(x),y)\in K'$. So $K'$ is a compact saturated subset of $K$.

\emph{Step 2: $K'=K$.} It includes $(V\times Y)\cap A$, and $V\times Y$ meets $A$, because $e\in V\cap E$. By Lemma~\ref{lem:large}, applied in $X\times
Y$ to the open set $V\times Y$ and to the compact saturated set $K'$, we get $K'=K$. Hence
$E\subseteq\pi_X(K)\subseteq Q$, which contradicts $e'\in E\setminus Q$.
\end{proof}

\begin{example}\label{ex:retractive}
The space $X=\N\cup\{a\}$ of Remark~\ref{rem:wf} is locally compact and coherent but not weakly
Hausdorff, so it does not satisfy condition (b) of Theorem~\ref{thm:positive}. Nor does it satisfy
(a), because its
irreducible subspace $\N$, whose saturation $\up0$ is compact, has no isolated point. But it
satisfies the hypothesis of Proposition~\ref{prop:retractive}, so $X\times Y$ is co-sober for every
co-sober space $Y$. For $n\in\N$ let $Q_n=\up n\cup\{a\}$, and define $\rho_n\colon X\to X$ by
$\rho_n(m)=\max(m,n)$ for $m\in\N$ and $\rho_n(a)=a$.
The set $Q_n$ is open, compact and saturated. The nonempty open sets of $X$ are the sets $\up k$ and
$\up k\cup\{a\}$, $k\in\N$. Under $\rho_n$, the preimage of $\up k$ is $\up k$ if $k>n$ and $\up0$ if
$k\le n$, and the preimage of $\up k\cup\{a\}$ is $\rho_n^{-1}(\up k)\cup\{a\}$. So $\rho_n$ is
continuous. Moreover $\rho_n(X)=Q_n$, $x\le\rho_n(x)$ for all $x\in X$, and $\rho_n$ fixes
the points of $Q_n$. If $m<n$ are natural numbers, then $Q_n$ contains $n$ and not $m$; and $Q_{n+1}$
contains $a$ and not $n$. So any two distinct points of $X$ are separated as the proposition
requires.
\end{example}

\subsection{Irreducible closed subspaces}\label{ssec:local}

\begin{proposition}\label{prop:localize}
Let $Z$ be a $T_0$ space, $K\in\KIrr(Z)$, and $A$ a subspace of $Z$ such that $\min K\subseteq A$ and
$K\cap A$ is compact; for instance, a closed subspace of $Z$ that includes $\min K$. If $A$ is
co-sober, then $K$ is principal.
\end{proposition}

\begin{proof}
We show that $K'=K\cap A$ is k-irreducible in the space $A$. As $A$ is co-sober, $K'$ then has a
least element, and this is the least element of $K$.

\emph{Step 1: $K'\in\Q(A)$.} The set $K'$ is compact by hypothesis; it is nonempty, because $\min K\ne\emptyset$; and it is a saturated
subset of the space $A$, because $K$ is saturated in $Z$.

\emph{Step 2: $K'\in\KIrr(A)$.} Let $K'=C_1\cup C_2$ with $C_1,C_2\in\Q(A)$. The sets $\up_ZC_1$ and $\up_ZC_2$ are
compact, saturated and included in $K$, and their union includes $\up_Z\min K=K$. As $K$ is
k-irreducible, $K=\up_ZC_i$ for some $i$. Then every $m\in\min K$ is above some $c\in C_i$, and $c=m$
because $c\in K$ and $m$ is minimal in $K$; thus $\min K\subseteq C_i$. Every point of $K'$ is above
a point of $\min K$ and belongs to $A$; as $C_i$ is saturated in $A$, we get $K'=C_i$.

\emph{Step 3: $K$ is principal.} As $A$ is co-sober, $K'=\up_Aa_0$ for some $a_0\in K'$. Every $m\in\min K$
belongs to $K'$, so $a_0\le m$, and $a_0=m$ by the minimality of $m$ in $K$. Hence
$\min K=\{a_0\}$ and $K=\up_Za_0$.
\end{proof}

\begin{corollary}\label{cor:localize}
Let $X$ and $Y$ be $T_0$ spaces.
\begin{enumerate}[label=(\roman*),align=right]
  \item $X$ is co-sober if and only if every irreducible closed subspace of $X$ is co-sober.
  \item The following are equivalent: $X\times Y$ is co-sober; $F\times Y$ is co-sober for every
        irreducible closed subspace $F$ of $X$; $F\times G$ is co-sober for all irreducible closed
        subspaces $F$ of $X$ and $G$ of $Y$.
  \item Let $X$ be sober. Then the irreducible closed subspaces of $X$ are the sets $\dn x$,
        $x\in X$. So $X$ is co-sober if and only if $\dn x$ is co-sober for every $x\in X$. And
        $X\times Y$ is co-sober for every co-sober space $Y$ if and only if $\dn x\times Y$ is
        co-sober for every $x\in X$ and every co-sober space $Y$.
\end{enumerate}
\end{corollary}

\begin{proof}
Closed subspaces of co-sober spaces are co-sober (Lemma~\ref{lem:subspaces}), and $F\times Y$ and
$F\times G$ are closed subspaces of $X\times Y$. This gives the implications from the whole space to
the subspaces. For the converse implications let $K$ be a k-irreducible subset of $X$, respectively
of $X\times Y$. By Lemma~\ref{lem:minimal}, $\min K$ is an irreducible subspace. In (i) its closure
$F$ is an irreducible closed subset of $X$, and Proposition~\ref{prop:localize} applies to $A=F$. In
(ii) the images of $\min K$ under the two projections are irreducible, so their closures $F$ and $G$
are irreducible closed subsets of $X$ and $Y$. The sets $F\times Y$ and $F\times G$ are closed and
include $\min K$, and Proposition~\ref{prop:localize} applies to $A=F\times Y$ and to $A=F\times G$.
(iii) In a sober space the irreducible closed sets are the closures $\dn x$ of the points.
\end{proof}

\begin{corollary}\label{cor:localpositive}
Let $X$ be a $T_0$ space such that every irreducible closed subspace of $X$ satisfies condition
\textup{(a)} or condition \textup{(b)} of Theorem~\ref{thm:positive}, or the hypothesis of
Proposition~\ref{prop:retractive}. Then $X\times Y$ is co-sober for every co-sober space $Y$. In
particular this holds for a sober space $X$ in which each set $\dn x$, $x\in X$, is finite or
totally ordered by the specialization order.
\end{corollary}

\begin{proof}
The first statement follows from Corollary~\ref{cor:localize}(ii), Theorem~\ref{thm:positive} and
Proposition~\ref{prop:retractive}. For the second, the irreducible closed subspaces of a sober space
are the sets $\dn x$ (Corollary~\ref{cor:localize}(iii)). A finite $T_0$ space is scattered, because in a finite space the
saturation of a point is open, so that a maximal element of a nonempty subspace is an isolated point
of it. So finite spaces satisfy (a), as in the proof of Corollary~\ref{cor:classes}(ii). A space with total
specialization order satisfies (b), by Lemma~\ref{lem:wH}(ii).
\end{proof}

\section{Continuous L-domains}\label{ssec:Ldomain}

A subset of a poset is \emph{directed} if it is nonempty and any two of its elements have an upper
bound in it; a \emph{dcpo} is a poset in which every directed subset has a supremum. Throughout this
section $M$ is a dcpo. A subset $O$ of $M$ is \emph{Scott-open} if it is an upper set and every
directed set whose supremum belongs to $O$ meets $O$; these sets form the \emph{Scott topology}
\cite{GHKLMS03}, and $\Sig M$ denotes $M$ with this topology. Its closed sets are lower sets, and
every $\dn z$ is Scott-closed, because a directed set whose supremum is not in $\dn z$ is not
included in $\dn z$. So $\dn z$ is the closure of $\{z\}$, and the specialization order of $\Sig M$
is the order of $M$. We write $x\ll y$ if $x$ is \emph{way below} $y$, that is, if every directed set $D$ with $y\le\sup D$ has a
member $d\ge x$. The dcpo $M$ is \emph{continuous} if for every $y\in M$ the set $\{x\in M:x\ll y\}$
is directed and has supremum $y$. We use two standard facts about a continuous dcpo $M$
\cite[Section~II-1]{GHKLMS03}: the sets $\{v\in M:u\ll v\}$, $u\in M$, are Scott-open, and $\Sig M$
is sober.

Let $z\in M$. The set $\dn z$ is a dcpo in which directed suprema are those of $M$. We need two
facts.

\textup{(L1)} \emph{The topology that $\Sig M$ induces on $\dn z$ is the Scott topology of the dcpo
$\dn z$.} Indeed, the trace on $\dn z$ of a Scott-open subset of $M$ is Scott-open in $\dn z$.
Conversely, let $U\subseteq\dn z$ be Scott-open in $\dn z$, and put $U'=U\cup(M\setminus\dn z)$.
Then $U'$ is an upper set of $M$. A directed subset $D$ of $M$ whose supremum lies in $U'$ either is
not included in $\dn z$, or is a directed subset of $\dn z$ whose supremum lies in $U$; in both
cases $D$ meets $U'$. So $U'$ is Scott-open in $M$, and $U'\cap\dn z=U$.

\textup{(L2)} \emph{If $M$ is continuous, then $\dn z$ is a continuous dcpo}
\cite[Corollary~1.7]{Jung89}. Indeed, let $y\in\dn z$. If $x\ll y$ in $M$, then $x\in\dn z$ and
$x\ll y$ in $\dn z$, because a directed subset of $\dn z$ is a directed subset of $M$ with the same
supremum. So the set $S$ of all elements way below $y$ in $M$ is a directed subset of $\dn z$ with
supremum $y$, and its members are way below $y$ in $\dn z$. If $x_1$ and $x_2$ are way below $y$ in
$\dn z$, then each of them is below a member of $S$, so both are below one member of $S$. Hence the
elements way below $y$ in $\dn z$ form a directed set with supremum $y$.

A \emph{continuous lattice} is a continuous dcpo that is a complete lattice. We call a continuous
dcpo $M$ a \emph{continuous L-domain} if $\dn z$ is a complete lattice for every $z\in M$. These are
the continuous L-domains of Jung \cite[Section~2.2]{Jung89}, except that Jung also requires a least
element, which is not needed here. Every continuous lattice is a continuous L-domain, and so is
every continuous dcpo with a least element in which every subset with an upper bound has a
supremum.

\begin{lemma}\label{lem:contlattice}
Let $L$ be a continuous lattice. Then $\Sig L$ satisfies condition \textup{(b)} of
Theorem~\ref{thm:positive}. Hence $\Sig L\times Y$ is co-sober for every co-sober space $Y$.
\end{lemma}

\begin{proof}
\emph{Local compactness.} Let $x$ lie in a Scott-open set $O$. As $\{u:u\ll x\}$ is directed with
supremum $x$, some $u\ll x$ lies in $O$. Then $x\in\{v:u\ll v\}\subseteq\up u\subseteq O$, the first
of these sets is Scott-open, and $\up u$ is compact.

\emph{Coherence.} The join map $j\colon\Sig L\times\Sig L\to\Sig L$, $j(a,b)=a\vee b$, is continuous.
Indeed, let $O$ be Scott-open with $a\vee b\in O$. The joins $u\vee v$ with $u\ll a$ and $v\ll b$ form
a directed set with supremum $a\vee b$, because $\{u:u\ll a\}$ and $\{v:v\ll b\}$ are directed with
suprema $a$ and $b$; so some such $u\vee v$ lies in $O$. Then $\{a':u\ll a'\}\times\{b':v\ll b'\}$ is
an open neighbourhood of $(a,b)$, and $j$ maps it into the upper set $O$. Now let
$Q_1,Q_2\in\Q(\Sig L)$. As they are upper sets and $x=x\vee x$, we have $Q_1\cap Q_2=j(Q_1\times
Q_2)$, which is compact.

\emph{Weak Hausdorffness.} The space $\Sig L$ is sober, hence well-filtered, and so weakly Hausdorff
by Lemma~\ref{lem:wH}(i).
\end{proof}

\begin{corollary}\label{cor:Ldomain}
Let $M$ be a continuous L-domain. Then $\Sig M\times Y$ is co-sober for every co-sober space $Y$. In particular
$\Sig M$ is co-sober.
\end{corollary}

\begin{proof}
\emph{Step 1: reduction.} The space $\Sig M$ is sober. By Corollary~\ref{cor:localize}(iii) it
suffices to show that, for every $z\in M$, the subspace $\dn z$ of $\Sig M$ has a co-sober product
with every co-sober space.

\emph{Step 2: the subspace $\dn z$.} This subspace is $\Sig(\dn z)$, by \textup{(L1)}, and $\dn z$
is a continuous dcpo, by \textup{(L2)}; and $\dn z$ is a complete lattice. So $\dn z$ is a
continuous lattice, and Lemma~\ref{lem:contlattice} applies.
\end{proof}

Theorem~\ref{thm:positive} does not apply directly to these spaces, as the next example shows.

\begin{example}\label{ex:Ldomain}
Let $M$ consist of a least element $\bot$, of elements $c_n$, $n\in\N$, and of two copies
$\{s_a:0<s\le1\}$ and $\{s_b:0<s\le1\}$ of $(0,1]$. The order is given by $\bot<s_a\le t_a$ and $\bot<s_b\le
t_b$ for $s\le t$, and $s_a<c_n$, $s_b<c_n$ for all $s$ and $n$. So $M$ consists of two copies of
the unit interval with a common least element, and of infinitely many pairwise incomparable upper
bounds $c_n$ of both. A directed subset of $M$ has a greatest element, or it is included in one of
the two chains and has its supremum there. So $M$ is a dcpo; $s_a\ll t_a$ for $s<t$; $c_n\ll c_n$
for every $n$; and $M$ is continuous. The sets $\dn s_a$, $\dn s_b$ and $\dn\bot$ are chains with a
least and a greatest element, and $\dn c_n$ is the union of the two chains with the greatest element
$c_n$ added; all of them are complete lattices. So $M$ is a continuous L-domain, and by
Corollary~\ref{cor:Ldomain} the product of $\Sig M$ with every co-sober space is co-sober.

The space $\Sig M$ is not coherent, so it does not satisfy condition (b) of
Theorem~\ref{thm:positive}. Indeed, the sets $\{c_n\}=\up c_n$ are Scott-open, so the intersection
$\{c_n:n\in\N\}$ of the compact saturated sets $\up(1/2)_a$ and $\up(1/2)_b$ is an infinite discrete
subspace, hence not compact. Nor does $\Sig M$ satisfy condition (a): the subspace $E=\{s_a:1/2\le s<1\}$ is a chain,
so it is irreducible, and its saturation $\up(1/2)_a$ is compact. But $E$ has no isolated
point, because a nonempty relatively open subset of $E$ is an upper set of $E$ with more than one
element.
\end{example}

\section{Weakly Hausdorff spaces}\label{sec:wH}

This section relates condition (b) of Theorem~\ref{thm:positive} and Lemmas~\ref{lem:minimal}
and~\ref{lem:box} to the results of Goubault-Larrecq \cite{GL23} on weakly Hausdorff spaces; no
statement or proof of Sections~\ref{sec:prelim}--\ref{ssec:Ldomain} depends on it.
Section~\ref{ssec:slc} characterizes the spaces that satisfy (b). Section~\ref{ssec:upper} shows
that local compactness cannot be omitted from (b) in Theorem~\ref{thm:positive}.
Section~\ref{ssec:lenses} treats lenses, and Section~\ref{ssec:frames} restates co-sobriety of a
sober space in terms of its lattice of open sets. Lemma~\ref{lem:directed},
Proposition~\ref{prop:slc}, Lemma~\ref{lem:sobrification} and Proposition~\ref{prop:lens}(ii) are
known, and so are the sobriety and the coherence in Proposition~\ref{prop:upper}; the references
are given where these results are stated.

Directed subsets of a space, and their suprema, refer to the specialization order. Recall from
Section~\ref{sec:prelim} that weak Hausdorffness may be tested on the sets $Q_1=\up x$ and
$Q_2=\up y$.

\subsection{The spaces that satisfy condition (b)}\label{ssec:slc}

\begin{lemma}[{\cite[proof of Proposition~4.3]{GL23}}]\label{lem:directed}
In a weakly Hausdorff space every irreducible closed subset is directed.
\end{lemma}

\begin{proof}
Let $C$ be an irreducible closed subset of a weakly Hausdorff space $X$, and let $x,y\in C$. If
$\up x\cap\up y$ did not meet $C$, then the open set $W=X\setminus C$ would include $\up x\cap\up
y$, and there would be open sets $U\supseteq\up x$ and $V\supseteq\up y$ with $U\cap V\subseteq W$.
Then $U\cap C$ and $V\cap C$ would be disjoint nonempty relatively open subsets of $C$, which is
impossible because $C$ is irreducible. So $x$ and $y$ have an upper bound in $C$.
\end{proof}

A $T_0$ space is a \emph{monotone convergence space} if every directed subset $D$ has a supremum
and every open set that contains $\sup D$ meets $D$; every sober space is a monotone convergence
space \cite[Exercise~O-5.15]{GHKLMS03}. A point is a \emph{limit} of an ultrafilter on a space if
all its open neighbourhoods belong to the ultrafilter. A space is \emph{locally strongly sober} if
the set of limits of every ultrafilter on it is empty or the closure of a unique point
\cite[Definition~VI-6.12]{GHKLMS03}. In the proofs below, local strong sobriety is used only through
a theorem of Goubault-Larrecq \cite[Theorem~3.5]{GL23}: \emph{a space is locally strongly sober if
and only if it is weakly Hausdorff, coherent and sober.} The next proposition is known; we state it
in the form in which condition (b) appears.

\begin{proposition}[{\cite[Corollary~VI-6.16]{GHKLMS03}, \cite[Remark~4.2]{GL23}}]\label{prop:slc}
For a $T_0$ space $X$ the following are equivalent:
\begin{enumerate}[label=(\roman*),align=right]
  \item $X$ is stably locally compact;
  \item $X$ is a monotone convergence space that satisfies condition \textup{(b)} of
        Theorem~\ref{thm:positive};
  \item $X$ is locally compact and locally strongly sober.
\end{enumerate}
\end{proposition}

\begin{proof}
(i)$\Rightarrow$(ii). A sober space is well-filtered, so $X$ is weakly Hausdorff by
Lemma~\ref{lem:wH}(i), and (b) holds; and $X$ is a monotone convergence space because it is sober.

(ii)$\Rightarrow$(i). A weakly Hausdorff monotone convergence space is sober
\cite[Proposition~4.3]{GL23}. Indeed, let $C$ be an irreducible closed subset of $X$. By
Lemma~\ref{lem:directed},
$C$ is directed; so it has a supremum $z$, and every open neighbourhood of $z$ meets $C$. As $C$ is
closed, $z\in C$, and $C\subseteq\dn z\subseteq C$. So $C$ is the closure of $z$, and of no other
point, because $X$ is $T_0$. Hence $X$ is sober; it is locally compact and coherent by (b).

(i)$\Leftrightarrow$(iii). By the theorem just quoted, (iii) says that $X$ is locally compact,
weakly Hausdorff, coherent and sober. This implies (i), and it follows from (i) by
Lemma~\ref{lem:wH}(i).
\end{proof}

The equivalence of (i) and (iii) is \cite[Corollary~VI-6.16]{GHKLMS03}. That of (i) and (ii) is
contained in \cite[Remark~4.2]{GL23}, which characterizes the stably locally compact spaces among
the monotone convergence spaces by conditions that are formally weaker than (ii). By
Proposition~\ref{prop:slc}, Corollary~\ref{cor:classes}(iv) is Theorem~\ref{thm:positive}(b) for
monotone convergence spaces, and it can be restated as follows: \emph{every locally compact,
locally strongly sober space has a co-sober product with every co-sober space.} Moreover, a weakly
Hausdorff space is coherent as soon as $\up x\cap\up y$ is compact for all points $x$ and $y$
\cite[Proposition~4.4]{GL23}; so the coherence required in (b) may be tested on these sets.

Condition (b) also holds for spaces that are not monotone convergence spaces.
Lemma~\ref{lem:wH}(ii) gives examples, such as $\N$ with the open sets $\emptyset$ and $\up n$,
$n\in\N$. More generally, let $P$ be a poset with its Alexandroff topology, and write $\up
F=\bigcup_{a\in F}\up a$ for $F\subseteq P$. The compact saturated subsets of $P$ are the sets $\up
F$ with $F$ finite, and they are open; so $P$ is locally compact. It is weakly Hausdorff
\cite[Proposition~2.2(3)]{GL23}. As $\up F_1\cap\up F_2$ is the union of the sets $\up a\cap\up b$
with $a\in F_1$ and $b\in F_2$, the space $P$ is coherent if and only if for all $x,y\in P$ the set
$\up x\cap\up y$ is $\up F$ for some finite set $F$ (see \cite[Example~4.7]{GL23}, where $P$ is a
dcpo). By
Theorem~\ref{thm:positive}, every poset with this property, for instance every poset in which any
two elements
have a supremum, has a co-sober product with every co-sober space; compare
Corollary~\ref{cor:classes}(ii).

We turn to sobrifications. Let $X$ be a $T_0$ space. Its \emph{sobrification} $X^s$ is the set of
all irreducible closed subsets of $X$ with the open sets $U^\diamond$, $U$ open in $X$, where
$A^\diamond=\{C\in X^s:C\cap A\ne\emptyset\}$ for $A\subseteq X$. It is a sober space
\cite[Chapter~8]{GL13}. We use three standard facts.

\textup{(S1)} \emph{For open sets $U,V$ of $X$ we have $(U\cap V)^\diamond=U^\diamond\cap
V^\diamond$.} Indeed, if $C\in
X^s$ meets $U$ and $V$, then it meets $U\cap V$, because $C$ is irreducible.

\textup{(S2)} \emph{The specialization order of $X^s$ is inclusion.} Indeed, if $C\subseteq C'$,
then every set $U^\diamond$ that contains $C$ contains $C'$; and if $C\not\subseteq C'$, then
$(X\setminus C')^\diamond$ contains $C$ and not $C'$.

\textup{(S3)} \emph{Let $\eta\colon X\to X^s$, $\eta(x)=\dn x$. For every $A\subseteq X$ we have
$\eta^{-1}(A^\diamond)=\up A$, and $A^\diamond$ is the saturation of $\eta(A)$ in $X^s$. Hence
$\eta$ is continuous, and $A^\diamond$ is compact and saturated in $X^s$ for every compact set
$A\subseteq X$.} Indeed, $\dn x$ meets $A$ if and only if $x\in\up A$; in particular
$\eta^{-1}(U^\diamond)=U$ for open $U$. A set $C\in X^s$ meets $A$ if and only if $\dn a\subseteq C$
for some $a\in A$, because $C$ is a lower set; by \textup{(S2)} this means that $C$ is above a point
of $\eta(A)$. The last statement follows from Lemma~\ref{lem:basic}(ii).

The next lemma is known. It follows from two remarks of Goubault-Larrecq \cite[Section~2 of the
revised version]{GL17} on the lattice of open sets, the second of which rests on a theorem of
Abramsky and Jung \cite[Theorem~7.2.19]{AJ94}. We include a direct proof.

\begin{lemma}[{see \cite[Section~2 of the revised version]{GL17}}]\label{lem:sobrification}
Let $X$ be a locally compact, coherent $T_0$ space. Then its sobrification $X^s$ is stably locally
compact.
\end{lemma}

\begin{proof}
As $X^s$ is sober, we have to show that it is locally compact and coherent.

\emph{Local compactness.} Let $C\in U^\diamond$ with $U$ open in $X$. Choose $x\in C\cap U$ and
$Q\in\Q(X)$ with $Q\subseteq U$ whose interior $V$ contains $x$. Then $C\in V^\diamond\subseteq
Q^\diamond\subseteq U^\diamond$, and $Q^\diamond$ is compact by \textup{(S3)}.

\emph{Coherence.} We proceed as in the proof of Lemma~\ref{lem:wH}(i): we write each of two
compact saturated subsets of $X^s$ as the intersection of a filtered family of sets $Q^\diamond$
with $Q\in\Q(X)$ (Claims~1--3), we combine the two families (Claim~4), and then we use that $X$ is
coherent and that $X^s$ is well-filtered. Let $\K_1,\K_2\in\Q(X^s)$. For $i=1,2$ let $\mathcal N_i$
be the set of all $Q\in\Q(X)$ such that $\K_i\subseteq V^\diamond$ for the interior $V$ of $Q$.

\emph{Claim 1: for every open set $U\subseteq X$ with $\K_i\subseteq U^\diamond$ there is
$Q\in\mathcal N_i$ with $Q\subseteq U$.} By the proof of local compactness above, every $C\in\K_i$
belongs to $V_C^\diamond$ for the interior $V_C$ of some $Q_C\in\Q(X)$ with $Q_C\subseteq U$. As
$\K_i$ is compact and nonempty, finitely many of the open sets $V_C^\diamond$ cover it. The
union $Q$ of the corresponding sets $Q_C$ is as required, because its interior includes each of the
corresponding sets $V_C$.

\emph{Claim 2: $\mathcal N_i$ is filtered.} It is nonempty by Claim~1 for $U=X$. If
$Q,Q'\in\mathcal N_i$ have the interiors $V,V'$, then $\K_i\subseteq
V^\diamond\cap(V')^\diamond=(V\cap V')^\diamond$ by \textup{(S1)}, and Claim~1 gives a member of
$\mathcal N_i$ that is included in $V\cap V'$.

\emph{Claim 3: $\K_i=\bigcap\{Q^\diamond:Q\in\mathcal N_i\}$.} The inclusion $\subseteq$ is
clear. Let $C\in X^s\setminus\K_i$. As $\K_i$ is saturated, there is an open set
$U\subseteq X$ with $\K_i\subseteq U^\diamond$ and $C\notin U^\diamond$. Choose $Q$ by
Claim~1; then $C\cap Q\subseteq C\cap U=\emptyset$, so $C\notin Q^\diamond$.

\emph{Claim 4: $\K_1\cap\K_2=\bigcap\{(Q_1\cap Q_2)^\diamond:Q_1\in\mathcal N_1,\
Q_2\in\mathcal N_2\}$.} Let $C\in\K_1\cap\K_2$, and let $Q_i\in\mathcal N_i$ have
the interior $V_i$. Then $C\in V_1^\diamond\cap V_2^\diamond=(V_1\cap
V_2)^\diamond\subseteq(Q_1\cap Q_2)^\diamond$. The other inclusion follows from Claim~3, because
$(Q_1\cap Q_2)^\diamond\subseteq Q_i^\diamond$.

As $X$ is coherent, each set $Q_1\cap Q_2$ in Claim~4 is compact, so $(Q_1\cap Q_2)^\diamond$ is
compact and saturated by \textup{(S3)}. By Claim~2 these sets form a filtered family. If one of
them is empty, then $\K_1\cap\K_2=\emptyset$ by Claim~4, and we are done. Otherwise we use that
$X^s$ is sober, hence well-filtered: the union of an open cover of $\K_1\cap\K_2$ includes
a member of this family, and this member is covered by finitely many sets of the cover. Hence
$\K_1\cap\K_2$ is compact.
\end{proof}

In particular, the sobrification of a space that satisfies (b) is stably locally compact; weak
Hausdorffness is not needed for this. By Corollary~\ref{cor:classes}(iv), the sobrification of a
locally compact, coherent space has a co-sober product with every co-sober space.

We can now characterize condition (b). One half of the next proposition is
Lemma~\ref{lem:directed}; the other half uses Lemma~\ref{lem:sobrification}.

\begin{proposition}\label{prop:charb}
A $T_0$ space $X$ satisfies condition \textup{(b)} of Theorem~\ref{thm:positive} if and only if
$X$ is locally compact and coherent and every irreducible closed subset of $X$ is directed.
\end{proposition}

\begin{proof}
If $X$ satisfies (b), then every irreducible closed subset of $X$ is directed, by
Lemma~\ref{lem:directed}. Conversely, let $X$ be locally compact and coherent, and let every
irreducible closed subset of $X$ be directed. By Lemmas~\ref{lem:sobrification}
and~\ref{lem:wH}(i), $X^s$ is weakly Hausdorff. Let $Q_1,Q_2\in\Q(X)$, and let $W\supseteq
Q_1\cap Q_2$ be open. Then $Q_1^\diamond\cap Q_2^\diamond\subseteq W^\diamond$: if $C\in X^s$
contains points $x_1\in Q_1$ and $x_2\in Q_2$,
then an upper bound of $x_1$ and $x_2$ in the directed set $C$ belongs to $Q_1\cap Q_2$, hence to
$W$. The sets $Q_1^\diamond$ and $Q_2^\diamond$ are compact and saturated by \textup{(S3)}. So
there are open sets $U,V\subseteq X$ with $Q_1^\diamond\subseteq U^\diamond$,
$Q_2^\diamond\subseteq V^\diamond$ and $U^\diamond\cap V^\diamond\subseteq W^\diamond$. Taking
preimages under $\eta$ we get $Q_1\subseteq U$, $Q_2\subseteq V$ and $U\cap V\subseteq W$, by
\textup{(S3)}. So $X$ is weakly Hausdorff.
\end{proof}

So weak Hausdorffness in condition (b) says that the irreducible closed sets are directed. For
instance, the space $X=\N\cup\{a\}$ of Remark~\ref{rem:wf} is locally compact and coherent, and
$X$ itself is an irreducible closed subset that is not directed.

\subsection{Local compactness cannot be omitted}\label{ssec:upper}

Throughout this subsection $L$ is a complete lattice, and $\up$, $\dn$ and $\vee$ refer to the
order of $L$. The \emph{upper topology} of $L$ has the sets $L\setminus\dn a$, $a\in L$, as a
subbase, and $\upsilon L$ denotes $L$ with this topology. It is known that $\upsilon L$ is sober
(\cite[Proposition~2.9]{XSXZ20}; see \cite[Corollary~2.5]{XYC26}) and coherent
\cite[Proposition~4.7]{XYC26}. The next proposition also contains its weak Hausdorffness, for which
we know no reference. We include short proofs of all its statements, so that it rests only on
results of \cite{GL23}.

\begin{proposition}\label{prop:upper}
Let $L$ be a complete lattice. Then the specialization order of $\upsilon L$ is the order of $L$,
and $\upsilon L$ is compact, sober, coherent and weakly Hausdorff. Hence $\upsilon L$ is locally
strongly sober.
\end{proposition}

\begin{proof}
For a finite set $F\subseteq L$ write $\dn F=\bigcup_{a\in F}\dn a$. The sets $L\setminus\dn F$
form a base of $\upsilon L$. So the closed sets are the intersections of sets of the form $\dn F$;
they are lower sets, and every set $\dn a$ is closed. Hence $\dn a$ is the closure of $\{a\}$, and
the specialization order of $\upsilon L$ is the order of $L$.

\emph{Compactness.} An open set that contains the least element of $L$ is an upper set, so it is
$L$. Hence every open cover of $L$ has $L$ as a member.

\emph{Sobriety.} Let $A$ be an irreducible closed set, and write $A=\bigcap_{i\in I}\dn F_i$ with
finite sets $F_i$. For each $i$ the irreducible set $A$ is included in the union of the finitely
many closed sets $\dn a$, $a\in F_i$, hence in $\dn a_i$ for some $a_i\in F_i$. Let $z$ be the
supremum of $A$ in $L$. Then $z\le a_i$ for all $i\in I$, so $z\in A$, and $A\subseteq\dn
z\subseteq A$. So $A$ is the closure of $z$, and of no other point.

\emph{Weak Hausdorffness.} Let $x,y\in L$, and let $W$ be an open set that includes $\up x\cap\up
y=\up(x\vee y)$. There is a finite set $F$ with $x\vee y\in L\setminus\dn F\subseteq W$. For every
$a\in F$ we have $x\vee y\not\le a$, so $x\not\le a$ or $y\not\le a$. Put $F_1=\{a\in F:x\not\le
a\}$ and $F_2=F\setminus F_1$. Then $U=L\setminus\dn F_1$ and $V=L\setminus\dn F_2$ are open sets
with $\up x\subseteq U$, $\up y\subseteq V$ and $U\cap V=L\setminus\dn F\subseteq W$.

\emph{Coherence.} The sets $\up x\cap\up y=\up(x\vee y)$ are compact, and a weakly Hausdorff space
with this property is coherent \cite[Proposition~4.4]{GL23}.

The last statement follows from \cite[Theorem~3.5]{GL23}.
\end{proof}

\begin{example}\label{ex:isbell}
Let $M$ be Isbell's complete lattice \cite{Isb82}, whose Scott space $\Sig M$ is not sober, and let
$L$ be $M$ with the reverse order. Then $\upsilon L$ is $M$ with its \emph{lower topology}, which
is generated by the complements of the principal filters of $M$. Wen and Xu
\cite[Example~2.8]{WX18} showed that this space is not co-sober; in fact a complete lattice with
its lower topology is co-sober if and only if its Scott space is sober
\cite[Corollary~2.5]{WX18} (see also \cite[Remark~4.3]{Giam26}). By Proposition~\ref{prop:upper}, $\upsilon L$ is compact, sober,
coherent and weakly Hausdorff. So local compactness cannot be omitted from condition (b) of
Theorem~\ref{thm:positive}, nor from Corollary~\ref{cor:classes}(iv): a compact, locally strongly
sober space need not be co-sober.
\end{example}

\subsection{Lenses}\label{ssec:lenses}

This subsection shows that Lemma~\ref{lem:box} uses weak Hausdorffness only through a property of
lenses (Proposition~\ref{prop:lens}, Corollary~\ref{cor:box}), and it describes the least lens
with a given saturation (Proposition~\ref{prop:leastlens}).

A \emph{lens} of a space $X$ is a nonempty set of the form $Q\cap C$ with $Q$ compact saturated and
$C$ closed \cite[Section~6]{GL23}. A lens $L$ is compact, so $\up L\in\Q(X)$; and $L=\up L\cap\cl
L$, because $\up L\subseteq Q$ and $\cl L\subseteq C$ if $L=Q\cap C$. For a space $X$ and a set
$Q\in\Q(X)$ we say that \emph{the map $x\mapsto\up x\cap Q$ is upper semicontinuous} if statement
\eqref{eq:usc} in the proof of Lemma~\ref{lem:box} holds, that is, if for every $x\in X$ and every
open set $U\supseteq\up x\cap Q$ there is an open set $O\ni x$ such that $\up x'\cap Q\subseteq U$
for all $x'\in O$.

\begin{proposition}\label{prop:lens}
Let $X$ be a $T_0$ space.
\begin{enumerate}[label=(\roman*),align=right]
  \item The map $x\mapsto\up x\cap Q$ is upper semicontinuous for every $Q\in\Q(X)$ if and only if
        $\dn L$ is closed for every lens $L$ of $X$.
  \item If $X$ is weakly Hausdorff, then $\dn L$ is closed for every lens $L$ of $X$
        \textup{(Goubault-Larrecq \cite[Theorem~6.4]{GL23})}.
  \item If $X$ is locally compact and $\dn L$ is closed for every lens $L$ of $X$, then $X$ is
        weakly Hausdorff.
\end{enumerate}
\end{proposition}

\begin{proof}
(i) Let $Q\in\Q(X)$, let $U$ be open, and put $L=Q\setminus U$. For $x\in X$ we have $\up x\cap
Q\subseteq U$ if and only if $x\notin\dn L$. So \eqref{eq:usc}, for this $Q$ and this $U$, says
that every point outside $\dn L$ has an open neighbourhood that is disjoint from $\dn L$, that is,
that $\dn L$ is closed. The sets $Q\setminus U$ with $Q\in\Q(X)$ and $U$ open are the lenses of $X$
and the empty set.

(ii) This follows from (i) and Step~1 of the proof of Lemma~\ref{lem:box}, which uses only that $X$
is weakly Hausdorff.

(iii) Let $Q_1,Q_2\in\Q(X)$, and let $W\supseteq Q_1\cap Q_2$ be open. By (i), statement
\eqref{eq:usc} holds for every member $Q$ of $\Q(X)$. We use it twice, both times with $W$ in the
place of $U$: first for $Q=Q_2$, and then for $Q=N$, where $N$ is a compact saturated neighbourhood
of $Q_1$ that we construct. In both cases an open set $O$ as in \eqref{eq:usc} satisfies $O\cap
Q\subseteq W$, because every $x'\in O\cap Q$ belongs to $\up x'\cap Q$. For every $x\in Q_1$ we have
$\up x\cap Q_2\subseteq W$, so there is an open set $O_x\ni x$ with $O_x\cap Q_2\subseteq W$. As $X$
is locally compact, there is $N_x\in\Q(X)$ with $N_x\subseteq O_x$ whose interior contains $x$.
Finitely many of these interiors cover $Q_1$; let $N$ be the union of the corresponding sets $N_x$,
and $U$ the interior of $N$. Then $N\in\Q(X)$, $Q_1\subseteq U$ and $N\cap Q_2\subseteq W$. For
every $y\in Q_2$ we now have $\up y\cap N\subseteq W$, so there is an open set $O'_y\ni y$ with
$O'_y\cap N\subseteq W$. Let $V$ be the union of the sets $O'_y$, $y\in Q_2$. Then $Q_2\subseteq
V$ and $U\cap V\subseteq N\cap V\subseteq W$.
\end{proof}

\begin{corollary}\label{cor:box}
Let $X$ be a coherent space in which $\dn L$ is closed for every lens $L$, let $Y$ be a $T_0$
space, $K\in\Q(X\times Y)$ and $Q\in\Q(X)$. Then $K\cap(Q\times Y)$ is compact.
\end{corollary}

\begin{proof}
The proof of Lemma~\ref{lem:box} uses weak Hausdorffness only to obtain \eqref{eq:usc}, which holds
here by Proposition~\ref{prop:lens}(i). Its Steps~2 and~3 apply without change.
\end{proof}

The property that the down-closures of lenses are closed is strictly weaker than weak
Hausdorffness: the one-point compactification of the rationals is a KC space, so it is coherent
and $\dn L=L$ is closed for each of its lenses $L$, but it is not weakly Hausdorff
\cite[Examples~4.9 and~6.5]{GL23}. (In this example the conclusion of Corollary~\ref{cor:box} is
evident, because $Q\times Y$ is closed.) For
locally compact spaces the two properties are equivalent, by Proposition~\ref{prop:lens}(ii)
and~(iii); so condition (b) of Theorem~\ref{thm:positive} does not become weaker if weak
Hausdorffness is replaced by the property of lenses. In the space $X=\N\cup\{a\}$ of
Remark~\ref{rem:wf}, for which the conclusion of Lemma~\ref{lem:box} fails, the set $\N=\up0$ is a
lens, and $\dn\N=\N$ is not closed, because every open set that contains $a$ meets $\N$.

By Lemma~\ref{lem:basic}(iii) a set $K\in\Q(X)$ is determined by $\min K$. The next proposition
describes the least lens that determines $K$.

\begin{proposition}\label{prop:leastlens}
Let $X$ be a $T_0$ space, $K\in\Q(X)$ and $L_K=K\cap\cl{\min K}$.
\begin{enumerate}[label=(\roman*),align=right]
  \item $L_K$ is a lens with $\up L_K=K$ and $\cl{L_K}=\cl{\min K}$, and $L_K\subseteq L$ for every
        lens $L$ with $\up L=K$.
  \item If $K$ is k-irreducible, then $L_K$ is irreducible.
  \item If $K$ is k-irreducible and $X$ is weakly Hausdorff, then $\cl{\min K}$ and $L_K$ are
        directed, and $K$ is principal if and only if $\min K$ is closed in $K$.
  \item If $K$ is k-irreducible and $X$ is sober, then $L_K=K\cap\dn z$ for the point $z=\sup\min
        K$ of Corollary~\ref{cor:sup}, and $z$ is the greatest element of $L_K$.
\end{enumerate}
\end{proposition}

\begin{proof}
(i) As $\min K\subseteq L_K\subseteq K$ and $K=\up\min K$ (Lemma~\ref{lem:basic}(iii)), we have
$\up L_K=K$; in particular $L_K$ is nonempty, so it is a lens. As $\min K\subseteq
L_K\subseteq\cl{\min K}$, the sets $L_K$ and $\min K$ have the same closure. Let $L$ be a lens with
$\up L=K$. Every $m\in\min K$ is above some $l\in L$, and $l=m$ because $l\in K$. So $\min
K\subseteq L$, and $L_K=K\cap\cl{\min K}\subseteq\up L\cap\cl L=L$.

(ii) By Lemma~\ref{lem:minimal}, $\min K$ is irreducible, and every set between an irreducible set
and its closure is irreducible.

(iii) By Lemma~\ref{lem:minimal} the closure of $\min K$ is an irreducible closed set, so it is
directed by
Lemma~\ref{lem:directed}. If $x,y\in L_K$, then an upper bound of $x$ and $y$ in $\cl{\min K}$
belongs to the upper set $K$, hence to $L_K$. So $L_K$ is directed. If $K=\up a$, then $\min
K=\{a\}=K\cap\dn a$ is closed in $K$. Conversely, let $\min K$ be closed in $K$, say $\min K=K\cap
F$ with $F$ closed in $X$. Then $\cl{\min K}\subseteq F$, so $L_K\subseteq K\cap F=\min K$. Hence
$\min K=L_K$ is directed. As distinct elements of $\min K$ are incomparable, $\min K$ is a
singleton, and $K$ is
principal by Lemma~\ref{lem:basic}(iii).

(iv) By the proof of Corollary~\ref{cor:sup}, $\cl{\min K}=\dn z$ and $z\in K$.
\end{proof}

Goubault-Larrecq \cite[Proposition~6.2(1)]{GL23} shows that the pair $(\up L,\cl L)$ is a
quasi-lens, in the sense defined there, for every lens $L$; by Proposition~\ref{prop:leastlens}(i),
the quasi-lens of $L_K$ is $(K,\cl{\min K})$. Part (iii) of the proposition extends the last
statement of Corollary~\ref{cor:sup} from sober spaces to weakly Hausdorff spaces: if $K$ is
k-irreducible and not principal, then $\min K$ is not closed in $K$. In a weakly Hausdorff monotone
convergence space, which is sober (see the proof of Proposition~\ref{prop:slc}), the directed set
$\cl{\min K}$ of (iii) has the greatest element $z$ of (iv).

The converse of Proposition~\ref{prop:leastlens}(ii) fails, and so does the converse of
Lemma~\ref{lem:minimal}: the sets $\min K$ and $L_K$ can be irreducible for a set $K\in\Q(X)$ that
is not k-irreducible. In $\N$ with the
cofinite topology \cite[Example~4.8]{GL23} every subset is compact and saturated; so $K=\N$ is the
union of two proper compact saturated subsets and is not k-irreducible, although $\min K=L_K=\N$
is irreducible. This happens even in stably compact spaces. Let
$X=\N\cup\{\omega\}$ with the open sets $\emptyset$ and $U\cup\{\omega\}$, $U\subseteq\N$ cofinite;
this is the sobrification of $\N$ with the cofinite topology. Its closed sets are $X$ and the
finite subsets of $\N$, so its
irreducible closed sets are $X$, the closure of $\omega$, and the sets $\{n\}$, $n\in\N$; hence
$X$ is sober. All upper sets of $X$ are compact, because every nonempty open set contains all but
finitely many points; so $X$ is compact, locally compact and coherent. Now $K=X$ belongs to
$\Q(X)$, and $\min K=\N$ carries the cofinite topology, so it is irreducible; hence so is
$L_K=X$. But $K$ is the union
of the compact saturated sets $A\cup\{\omega\}$ and $B\cup\{\omega\}$ for every partition of $\N$
into two nonempty sets $A$ and $B$; so $K$ is not k-irreducible.

\subsection{Frames of open sets}\label{ssec:frames}

Let $\mathcal O(X)$ be the lattice of open subsets of a space $X$, the \emph{frame of open sets}
of $X$. For sober spaces, the Hofmann--Mislove theorem translates co-sobriety into a property of
this frame (Proposition~\ref{prop:frames}). This is close to the origin of the notion:
Escard\'o, Lawson and Simpson introduced co-sober spaces as one of the hypotheses of a dual form
of that theorem, with Scott-open filters of compact saturated sets in the place of Scott-open
filters of open sets \cite[Section~8]{ELS04}. A \emph{filter} of $\mathcal O(X)$ is a nonempty
upper set of $\mathcal O(X)$ that is closed under binary intersections. It is
\emph{proper} if it does not contain $\emptyset$, \emph{Scott-open} if every family of open sets
that is directed by inclusion and whose union belongs to it has a member in it, and
\emph{completely prime} if every family of
open sets whose union belongs to it has a member in it. Completely prime filters are Scott-open,
and they are proper (consider the empty family). The intersection of two Scott-open filters is a
Scott-open filter. We call a Scott-open filter $\mathcal F$ \emph{meet-irreducible} if $\mathcal
F=\mathcal F_1\cap\mathcal F_2$ with Scott-open filters $\mathcal F_1,\mathcal F_2$ implies
$\mathcal F=\mathcal F_1$ or $\mathcal F=\mathcal F_2$. For a compact saturated set $Q$ the set
$\blacksquare Q$ of all open neighbourhoods of $Q$ is a Scott-open filter. The Hofmann--Mislove
theorem \cite[Theorem~II-1.20]{GHKLMS03} says that, for a sober space $X$, the map
$Q\mapsto\blacksquare Q$ is a bijection from the set of all compact saturated subsets of $X$, the
empty set included, onto the set of all Scott-open filters of $\mathcal O(X)$.

\begin{proposition}\label{prop:frames}
Let $X$ be a sober space.
\begin{enumerate}[label=(\roman*),align=right]
  \item A set $Q\in\Q(X)$ is k-irreducible if and only if the Scott-open filter $\blacksquare Q$ is
        meet-irreducible, and $Q$ is principal if and only if $\blacksquare Q$ is completely prime.
  \item $X$ is co-sober if and only if every proper meet-irreducible Scott-open filter of
        $\mathcal O(X)$ is completely prime.
\end{enumerate}
\end{proposition}

\begin{proof}
For compact saturated sets $Q_1,Q_2$ we have $\blacksquare(Q_1\cup Q_2)=\blacksquare
Q_1\cap\blacksquare Q_2$; and $\blacksquare Q_1=\blacksquare Q_2$ implies $Q_1=Q_2$, because a
saturated set is the intersection of its open neighbourhoods.

(i) Let $Q\in\Q(X)$. If $\blacksquare Q$ is meet-irreducible and $Q=Q_1\cup Q_2$ with
$Q_1,Q_2\in\Q(X)$, then $\blacksquare Q=\blacksquare Q_1\cap\blacksquare Q_2$, so $\blacksquare
Q=\blacksquare Q_i$ and $Q=Q_i$ for some $i$. Conversely, let $Q$ be k-irreducible and
$\blacksquare Q=\mathcal F_1\cap\mathcal F_2$ with Scott-open filters $\mathcal F_1,\mathcal F_2$.
By the Hofmann--Mislove theorem, $\mathcal F_1=\blacksquare Q_1$ and $\mathcal F_2=\blacksquare
Q_2$ for compact saturated sets $Q_1,Q_2$. Then $\blacksquare Q=\blacksquare(Q_1\cup Q_2)$, so
$Q=Q_1\cup Q_2$. Hence $Q=Q_i$ for some $i$: this is clear if $Q_1$ or $Q_2$ is empty, and
otherwise it holds because $Q$ is k-irreducible. So $\blacksquare Q=\mathcal F_i$.

If $Q=\up x$, then $\blacksquare Q$ is the set of all open neighbourhoods of $x$, which is
completely prime. Conversely, let $\blacksquare Q$ be completely prime. If every $x\in Q$ had an
open neighbourhood $U_x\notin\blacksquare Q$, then the union of the sets $U_x$ would belong to
$\blacksquare Q$ although no set $U_x$ does. So some $x\in Q$ has all its open neighbourhoods in
$\blacksquare Q$; that is, $Q\subseteq\up x$, and therefore $Q=\up x$.

(ii) By the Hofmann--Mislove theorem, the proper Scott-open filters of $\mathcal O(X)$ are the
filters $\blacksquare Q$ with $Q\in\Q(X)$. So (ii) follows from (i).
\end{proof}

Proposition~\ref{prop:frames} complements the description of the locally strongly sober spaces by
their frames in \cite[Section~5]{GL23}. There $\mathcal O(X)$ is called \emph{locally temperate} if
the join $\{U\cap V:U\in\mathcal F,\ V\in\mathcal G\}$ of any two Scott-open filters $\mathcal F$
and $\mathcal G$ is Scott-open. A sober space $X$ is locally strongly sober if and only if
$\mathcal O(X)$ is locally temperate \cite[Lemma~5.3]{GL23}. So local temperateness is a condition
on the joins of Scott-open filters, and co-sobriety is a condition on their intersections. For
sober spaces neither condition implies the other. The one-point compactification of the rationals
is sober and $T_1$, hence co-sober by Corollary~\ref{cor:classes}(i), but it is not weakly
Hausdorff \cite[Example~4.9]{GL23}, hence not locally strongly sober. The space of
Example~\ref{ex:isbell} is locally strongly sober and not co-sober. If, however, $\mathcal O(X)$
is locally temperate and a continuous lattice, then the sober space $X$ is stably locally compact
\cite[Remark~5.7 and Proposition~5.8]{GL23}, hence co-sober by Corollary~\ref{cor:classes}(iv).

\section{A question}\label{sec:questions}

By Lemma~\ref{lem:wH}(i) and Theorem~\ref{thm:positive}, the product of two locally compact, sober,
co-sober spaces is co-sober if one of them is coherent, that is, stably locally compact; coherence
is used in Lemma~\ref{lem:box}. We
ask whether it can be dropped.

\begin{question}\label{q:lc}
Let $X$ and $Y$ be locally compact, sober, co-sober spaces. Is $X\times Y$ co-sober?
\end{question}

By Corollary~\ref{cor:localize}(ii) and~(iii) it suffices to consider spaces $X$ and $Y$ with a
greatest element. Indeed, closed subspaces of locally compact sober spaces are locally compact and
sober, and closed subspaces of co-sober spaces are co-sober (Lemma~\ref{lem:subspaces}).

\subsection*{Acknowledgements}

We thank Jean Goubault-Larrecq for drawing our attention to \cite{GL23}, for his question about
the sobrification of a space that satisfies condition (b) (see
Lemma~\ref{lem:sobrification}), and for suggesting that we discuss the connection
with weakly Hausdorff spaces; Section~\ref{sec:wH} grew out of his remarks.

\subsection*{CRediT authorship contribution statement}

Kia Keng Giam: Conceptualization, Formal analysis, Investigation, \mbox{Writing -- original draft},
\mbox{Writing -- review \& editing}. Weng Kin Ho: Supervision, \mbox{Writing -- review \& editing}.

\paragraph{Funding.}This research did not receive any specific grant from funding agencies in the public, commercial, or
not-for-profit sectors.

\paragraph{Declaration of competing interest.}The authors declare that they have no known competing financial interests or personal relationships
that could have appeared to influence the work reported in this paper.

\paragraph{Data availability.}No data was used for the research described in the article.

\subsection*{Declaration of generative AI and AI-assisted technologies in the manuscript
preparation process}

During the preparation of this work the authors used Claude (Anthropic), an AI assistant, in order
to search the literature, to develop and check the arguments, and to draft the text. After using
this tool, the authors reviewed and edited the content as needed and take full responsibility for
the content of the published article.

\end{document}